\documentclass[12pt]{article}

\usepackage[T1]{fontenc}
\usepackage{lmodern}
\usepackage{amsmath,amssymb,amsthm,mathtools}
\usepackage[a4paper,margin=1in]{geometry}
\usepackage{microtype}
\usepackage{url}
\usepackage{currfile}
\usepackage{navigator}
\IfFileExists{\currfilename}{\embeddedfile{sourcefile}{\currfilename}}{}

\makeatletter
\def\@seccntformat#1{\csname the#1\endcsname.\ } 
\makeatother

\newtheorem{theorem}{Theorem}
\newtheorem{lemma}{Lemma}
\newtheorem{proposition}{Proposition}
\newtheorem{corollary}{Corollary}
\theoremstyle{definition}
\newtheorem{definition}{Definition}
\theoremstyle{remark}
\newtheorem{remark}{Remark}

\title{Minimum Volume of Capsule Trades}
\author{Minjia Shi%
\thanks{Key Laboratory of Intelligent Computing Signal Processing, Ministry of Education, School of Mathematical
Sciences, Anhui University, Hefei, China}%
, \
Denis S. Krotov%
\thanks{Sobolev Institute of Mathematics, Novosibirsk, Russia}%
, \
Wenhao Song%
\thanks{Correspponding author, \texttt{swh0605@outlook.com }}
\thanks{Department of Computer Science, Technion --- Israel Institute of Technology, Haifa, 3200003 Israel}%
}
\date{}

\newcommand\FF{\mathbb{F}}
\newcommand\AAA{A_{2}}
\begin{document}
\maketitle

\begin{abstract}
A {capsule} in the binary hypercube $Q_n$ is the union of two radius-$1$ balls whose centers are at distance $1$ or~$2$.
A {capsule trade} is a pair of partitions of the same nonempty subset of $Q_n$ into capsules, with no capsule common to both partitions.
The study of capsule trades is motivated by nearly perfect $1$-covering codes.
Using eigenfunctions of $Q_{n+1}$, we prove that the minimum volume of a capsule trade in~$Q_n$ is $2^{n/2-1}$ for every even $n\ge 4$.
We also classify extended capsule trades in $Q_7$, $Q_8$, and~$Q_9$.
In~$Q_9$, precisely the antipodal ones arise as differences of two complete partitions of the odd vertices into extended capsules.


\end{abstract}


\section{Introduction}\label{s:intro}
Trades arise naturally in many areas of combinatorics as local modifications that preserve the defining parameters of a combinatorial object. Informally, a trade consists of two disjoint collections of elementary configurations that have the same incidence with respect to the conditions defining the ambient structure. Consequently, one part of a trade can be replaced by the other without violating these conditions. This idea appears in various forms in the theory of block designs, Latin squares, perfect codes, orthogonal arrays, and other discrete structures.

The study of trades is motivated by several related problems. First, trades provide a basic switching operation for constructing new combinatorial objects from known ones and, in particular, for producing large families of objects with the same parameters. For this reason, small trades are especially important: a collection of independent small trades may give many independent switching choices and hence strong lower bounds on the number of distinct objects. Second, the possible sizes of trades and, in particular, their minimum size reflect local rigidity of the underlying combinatorial structure. Minimum trades are often highly structured and can therefore be classified explicitly. Finally, trades frequently admit algebraic representations, for example as integer-valued functions satisfying linear constraints or as eigenfunctions of suitable graphs. Such representations make it possible to apply spectral methods to questions about the minimum size and structure of trades.

An important feature of trades is that they are usually defined independently of the complete combinatorial objects that motivate them. In particular, a trade need not be contained in any complete object of the corresponding class, and trades may exist for a wider range of parameters of the ambient space than the objects themselves. A standard example is provided by perfect codes and perfect bitrades in Hamming graphs. If $q$ is a prime power, nontrivial $1$-perfect codes exist in $H(n,q)$ for
$n=\frac{q^\ell-1}{q-1}$,
whereas for non-prime-power $q$ no nontrivial $1$-perfect codes are known. On the other hand, for every $q\geq2$, perfect bitrades exist in $H(n,q)$ whenever $n\equiv1\pmod q$; see \cite{MogSol2020}. Thus, the study of trades is not merely a study of local differences between already existing complete objects, but may have its own range of existence and its own structural questions.

When a combinatorial object admits several equivalent descriptions, which properties of each description should be retained to obtain equivalent notions of a trade? For example, Bespalov and Krotov~\cite{BesKro2025} gave five equivalent definitions of extended $1$-perfect bitrades in Hamming graphs, based on puncturing, uniform packing, complete regularity, diameter perfection, and spectral conditions.

In the present paper we consider trades related to nearly perfect $1$-covering codes (NP1CCs) in the binary Hamming spaces $Q_n=H(n,2)$. NP1CCs can be viewed, in particular, as tight packings of certain subsets of $Q_n$, called capsules, and they are also related, after extension, to packings by quasiballs whose centers form diamonds in $Q_{n+1}$; see~\cite{EtzKroShiSon2026}. We address the same question for these two representations. The natural definitions of capsule trades and diamond trades are not equivalent. For even $n$, we show that an equivalent description of capsule trades in terms of diamond balls is obtained by requiring disjointness within each part only on odd vertices while retaining equality of covering multiplicities on all vertices.

The main result of this paper is a sharp lower bound on the volume of a capsule trade (Theorem~\ref{th:LB}). We also establish connections between capsule trades and eigenfunctions of the hypercube (Corollaries~\ref{cor:pm1} and~\ref{cor:det}) and between capsule trades and diamond trades (Theorems~\ref{th:c-d} and~\ref{th:c-d2}). Finally, we present a computer classification of extended capsule trades in dimensions $7$, $8$, and~$9$.

\section{Main definitions and the result}

\begin{definition}[hypercube and related concepts]
The hypercube $Q_N$ is the graph on the set of binary words of length~$N$, treated as vectors of $\FF_2^N$, where two words are adjacent if and only if they differ in exactly one coordinate. The natural minimum-path distance $d(x,y)$ in $Q_N$ is called the Hamming distance and equals the number of positions in which the words $x$ and $y$ differ. The number of nonzeros in a word~$x$ is called its \emph{weight}. A word is called \emph{even} or \emph{odd} according as its
weight is even or odd. For a word $x$, let
$
\Gamma(x)=\{y\in\FF_2^{N}:d(x,y)=1\}
$
denote its neighborhood and $
B(x)=\Gamma(x) \cup \{x\}
$
the radius-$1$ ball centered at~$x$.
\end{definition}

\begin{definition}[capsule and related concepts]
Let $a,b$ be two vertices of $Q_{n}$ at distance $1$ or~$2$. The set
\[
K=B(a)\cup B(b)
\]
is called a \emph{capsule}. The
vertices $a$ and $b$ are called the \emph{centers} of the capsule $K$ and the \emph{partners} of each other; we write
\[
C(K)=\{a,b\}.
\]
The two elements of $M(K)=B(a)\cap B(b)$ are called the \emph{midwords} of $K$. Note that if $d(a,b)=1$ then $M(K)=\{a,b\}=C(K)$.
\end{definition}

\begin{definition}[capsule trade and related concepts]
\label{d:c-t}
A \emph{capsule trade} is a pair $({\mathcal X},{\mathcal Y})$ of nonempty disjoint collections of
capsules such that
\begin{enumerate}
    \item the capsules in ${\mathcal X}$ are pairwise disjoint;
     the capsules in ${\mathcal Y}$ are pairwise disjoint;
    \item
    \( \displaystyle
    \sum_{K\in {\mathcal X}}\chi_K=\sum_{K\in {\mathcal Y}}\chi_K
    \) (the unions of the capsules in the two collections coincide).
\end{enumerate}
\end{definition}
The common value $|{\mathcal X}|=|{\mathcal Y}|$ is called the \emph{volume} of the trade.

In Section~\ref{s:ext}, we define extended versions of capsule trades, called e-trades, and show their equivalence to capsule trades. E-trades are more convenient to use in the proof.

\begin{theorem}\label{th:LB}
   If $({\mathcal X},{\mathcal Y})$ is a capsule trade in $Q_{n}$ (equivalently, an e-trade in $Q_{n+1}$), where $n\ge 4$ is even, then
   $|{\mathcal X}|=|{\mathcal Y}| \ge 2^{n/2-1}$.
   Moreover, this bound is tight.
\end{theorem}

\section{Motivation}
\label{s:motiv}
The study of capsule trades is motivated by the study of optimal $1$-covering codes.
A code $C\subset \FF_2^{n}$ is called \emph{$1$-covering} if $\FF_2^{n} = \bigcup_{c\in C} B(c)$.
\begin{proposition}[see \cite{vanWee1988,BorEtzRoth2025}]
If $n$ is even, then every $1$-covering code $C$ in $Q_n$ satisfies the following bound:
\begin{equation}\label{eq:Clb}
    |C| \ge 2\cdot\frac {|\FF_2^n|}{|K|},
\end{equation}
where $|K|=2n$ is the cardinality of any capsule in~$Q_n$. Moreover, any code $C$ that attains bound~\eqref{eq:Clb} is equivalent to a partition of $\FF_2^{n}$ into capsules (namely, $C$ is the set of centers of the capsules in the partition). Such a partition exists if and only if $n=2^l$ for some positive integer~$l$.
\end{proposition}
If we have two different codes attaining bound~\eqref{eq:Clb} (such codes are called NP1CCs, nearly perfect $1$-covering codes), then the differences  ${\mathcal X}={\mathcal P}\setminus {\mathcal P}'$, ${\mathcal Y}={\mathcal P}'\setminus {\mathcal P}$ of the corresponding partitions ${\mathcal P}$, ${\mathcal P}'$ of $\FF_2^n$ into capsules form a capsule trade $({\mathcal X},{\mathcal Y})$. However, capsule trades can exist for each even~$n\ge 4$, not only for powers of~$2$.
\begin{remark}
Actually, for odd~$n$ capsule trades can also exist, but their study is less motivated because they are not related to a bound of form~\eqref{eq:Clb}. For odd~$n$, we have the weaker sphere-covering bound $|C|\ge |\FF_2^n|/|B(x)|$, which is tight for $n$ of form $2^l-1$ (Hamming codes),
when the corresponding optimal codes ($1$-perfect codes) are equivalent to partitions of the Hamming space into radius-$1$ balls.
The corresponding trades are studied not only in the binary case,
but also in an arbitrary Hamming space $H(n,q)$ ($n\equiv 1\bmod q$ is a necessary and sufficient condition for their existence);
their minimum volume is unknown for $q>4$, $n>q+1$.
\end{remark}

\section{Extended version of trades}
\label{s:ext}

\begin{definition}[e-capsule and related concepts]
Let $a,b$ be two even vertices of $Q_{n+1}$ at distance~$2$. The set
\[
K=\Gamma(a)\cup\Gamma(b)
\]
is called an \emph{extended capsule}, or briefly an \emph{e-capsule}. The
vertices $a$ and $b$ are called the \emph{centers} of the e-capsule $K$ and the \emph{partners} of each other; we write
\[
C(K)=\{a,b\}.
\]
The two common neighbors of $a$ and $b$ are called the \emph{midwords} of $K$; we write
\[
M(K)=\Gamma(a)\cap\Gamma(b).
\]
\end{definition}

Since the centers are even, every vertex of an e-capsule is odd, including the midwords. 

\begin{definition}[e-trade]
\label{d:e-c-t}
An \emph{e-capsule trade} or, for short, a \emph{e-trade} is a pair $({\mathcal X},{\mathcal Y})$ of nonempty disjoint collections of
e-capsules such that
\begin{enumerate}
    \item the e-capsules in ${\mathcal X}$ are pairwise disjoint,
     and the e-capsules in ${\mathcal Y}$ are pairwise disjoint;
    \item
    \( \displaystyle
    \sum_{K\in {\mathcal X}}\chi_K=\sum_{K\in {\mathcal Y}}\chi_K
    \) (the unions of the capsules in the two collections coincide).
\end{enumerate}
\end{definition}
The next group of defined concepts and notations is applicable to both capsule and e-capsule trades.
\begin{definition}
For a trade (i.e., capsule or e-capsule trade) $({\mathcal X},{\mathcal Y})$ and ${\mathcal Z}\in\{{\mathcal X},{\mathcal Y}\}$, put
\[
C_{\mathcal Z}=\bigcup_{K\in {\mathcal Z}}C(K)\quad
\text{and}
\quad
M_{\mathcal Z}=\bigcup_{K\in {\mathcal Z}}M(K).
\]
Thus, $C_{\mathcal X}$ and $C_{\mathcal Y}$ are the sets of centers of the (e-)capsules in ${\mathcal X}$ and~${\mathcal Y}$, respectively, while $M_{\mathcal X}$ and $M_{\mathcal Y}$ are the corresponding sets of midwords.
\end{definition}

\begin{definition}[minimal trade]
A trade $({\mathcal X},{\mathcal Y})$ is called \emph{minimal} if there is no proper subtrade, i.e., a trade $({\mathcal X}',{\mathcal Y}')$ such that ${\mathcal X}'\subsetneq {\mathcal X}$, ${\mathcal Y}'\subsetneq {\mathcal Y}$.
\end{definition}

\begin{definition}[equivalent trades, automorphism group]
Two trades are \emph{equivalent} if an automorphism of the hypercube maps one to the other, possibly interchanging their two components. The \emph{automorphism group} of a trade is the subgroup of the automorphism group of the ambient hypercube preserving the unordered pair $\{{\mathcal X},{\mathcal Y}\}$.
\end{definition}

\begin{definition}[antipodal trade]
A trade $({\mathcal X},{\mathcal Y})$ is called \emph{antipodal} if every midword of the trade is the antipode of a center, i.e.,
\[
M_{\mathcal X}\cup M_{\mathcal Y}\subseteq \{x+11...1:x\in C_{\mathcal X}\cup C_{\mathcal Y}\};
\]
otherwise, it is called \emph{nonantipodal}.
\end{definition}

To establish the correspondence between capsule trades and e-trades, we define two extension functions $x\to x^+$ and $x\to x^-$
from the vertex set of $Q_n$ to the vertex set of $Q_{n+1}$. If $x$ is even, then $x^+=x0$ and $x^-=x1$;
otherwise, $x^+=x1$ and $x^-=x0$. 
If $S$ is a set of vertices, then we define
$S^-=\{s^-:\ s\in S\}$; if $S$ is a collection of sets of vertices, then we define
$S^-=\{T^-:\ T\in S\}$.

\begin{lemma}\label{l:+-}
(i) A set $K$ of vertices of $Q_n$ is a capsule with centers $a$, $b$ if and only if $K^-$ is an e-capsule with centers $a^+$,~$b^+$.

(ii) Let ${\mathcal X}$ and ${\mathcal Y}$ be two collections of subsets of the vertex set of~$Q_n$. Then $({\mathcal X},{\mathcal Y})$ is a capsule trade if and only if $({\mathcal X}^-,{\mathcal Y}^-)$ is an e-trade. 
\end{lemma}
\begin{proof}
The key observations are the following: 
\begin{itemize}
    \item[(*)] $x^+$ ($x^-$) is a bijection between the vertex set of~$Q_n$ and the set of even (respectively, odd) vertices of $Q_{n+1}$; 
    \item[(**)] $d(x^+,y^+)=2$ if and only if $d(x,y)\in\{1,2\}$;
    \item[(***)] for a vertex $x$ of $Q_n$, we have
$B(x)^- = \Gamma(x^+)$.
\end{itemize}
(*) and (**) are obvious. To prove (***), assume without loss of generality that $x$ is even and take $y\in B(x)$.
If $y=x$, then $d(y^-,x^+)=d(x1,x0)=1$ and hence  
$y^-\in \Gamma(x^+)$.
If $y\in \Gamma(x)$, then $y$ is odd and $d(y^-,x^+)=d(y0,x0)=d(y,x)=1$ and hence again
$y^-\in \Gamma(x^+)$. We have proven $B(x)^- \subseteq \Gamma(x^+)$. Since $|B(x)^-| = |\Gamma(x^+)|$, we have (***).

With (*)--(***) in mind, assertions (i) and (ii) are straightforward from the definitions.
\end{proof}

Readily, the extension preserves the (non)minimality of trades. If \(n\) is even, it also preserves their (non)antipodality. Equivalent capsule trades correspond to equivalent e-trades, but the converse is not true: by projecting an e-trade $({\mathcal X},{\mathcal Y})$ in different coordinates, one can potentially obtain nonequivalent capsule trades, whose extensions are equivalent to~$({\mathcal X},{\mathcal Y})$.

\section{Proof of the lower bound in Theorem~\ref{th:LB}}\label{s:proofLB}
Let $A$ be the adjacency matrix of $Q_{n+1}$, and let $\AAA $ be the
$0$--$1$ matrix whose rows and columns are indexed by the vertices of the
hypercube and whose $(x,y)$-entry equals $1$ if and only if $d(x,y)=2$. We
identify these matrices with the corresponding linear operators on real-valued
functions on $\FF_2^{n+1}$. Thus,
\[
A\beta(x)=\sum_{y:d(x,y)=1}\beta(y),\qquad
\AAA \beta(x)=\sum_{y:d(x,y)=2}\beta(y).
\]
Counting walks of length $2$ from a fixed vertex gives the well-known relation
\begin{equation}\label{eq:A2}
A^2=(n+1)I+2\AAA , \qquad 
\AAA  = \frac {A^2 - (n+1)I}{2}.
\end{equation}

For an e-trade $({\mathcal X},{\mathcal Y})$, define
\[
\gamma=\chi_{C_{\mathcal X}}-\chi_{C_{\mathcal Y}},\qquad
\mu=\chi_{M_{\mathcal X}}-\chi_{M_{\mathcal Y}},
\]
where $\chi_S$ is the characteristic function of a subset $S$ of the vertex set of $Q_{n+1}$.
The function $\gamma$ is zero on all odd vertices, whereas $\mu$ is zero on all even
vertices.

We note that $\gamma$ is nonzero. Indeed, because the e-capsules in ${\mathcal X}$ are
pairwise disjoint, every vertex of $C_{\mathcal X}$ has exactly one vertex of $C_{\mathcal X}$ at
distance $2$, namely the other center of the same e-capsule. In particular,
$C_{\mathcal X}$ uniquely determines the collection ${\mathcal X}$. The same holds for ${\mathcal Y}$. Hence
$\gamma=0$ would imply $C_{\mathcal X}=C_{\mathcal Y}$ and therefore ${\mathcal X}={\mathcal Y}$, contrary to the assumption
that ${\mathcal X}$ and ${\mathcal Y}$ are nonempty and disjoint.

\begin{lemma}[{see, e.g., \cite[Sect. 9.2.D]{BCN}}]\label{lem:A2eig}
For the distance-$2$ adjacency matrix $\AAA$ of $Q_{N}$,
the space of real-valued functions on the vertices of $Q_{N}$ is the direct sum of the pairwise orthogonal eigenspaces corresponding to the eigenvalues 
$\mu_0$, $\mu_1$, \ldots, $\mu_{\lfloor N/2 \rfloor}$ of $\AAA $, where
$\mu_0 > \mu_1 > \ldots > \mu_{\lfloor N/2 \rfloor} = -\lfloor N/2 \rfloor $.
\end{lemma}
\begin{proof}
The decomposition and the orthogonality follow from the fact that $\AAA $ is symmetric. The concrete eigenvalues $\mu_i = \frac{(N-2i)^2-N}{2}\ge -\lfloor N/2 \rfloor$, $i=0,\ldots,\lfloor N/2 \rfloor$, are obtained from $\AAA = \frac{A^2-NI}{2}$ and the well-known eigenvalues $N-2i$, $i=0,1,...,N$, of the adjacency matrix~$A$ of~$Q_{N}$
(they can also be found directly from the eigenfunctions $\phi_y(x) = (-1)^{\langle x,y \rangle}$).
\end{proof}
\begin{lemma}\label{lem:A2f}
For every e-trade $({\mathcal X},{\mathcal Y})$ in $Q_{n+1}$, where $n$ is even,
\[
\AAA \gamma=-\frac n2 \gamma,
\]
i.e., $\gamma$ is an eigenfunction of~$\AAA $ corresponding to its minimum eigenvalue~$-n/2$.
\end{lemma}

\begin{proof}  
We first prove the following:
\begin{itemize} 
    \item [(*)]
    If $\gamma(x)=1$, then $\displaystyle \AAA \gamma(x) \le -\frac n2$;\\[0.5ex]
    if $\gamma(x)=-1$, then $\displaystyle \AAA \gamma(x) \ge \frac n2$;
\end{itemize}
Indeed,
take $x$ such that $\gamma(x)=1$, i.e.,
$x \in C_{\mathcal {X}}\setminus C_{\mathcal {Y}}$.
Since the e-capsules in ${\mathcal X}$ are pairwise disjoint, exactly one
vertex of $C_{\mathcal X}$ is at distance $2$ from $x$, namely the partner of~$x$.
We next estimate the number of vertices of $C_{\mathcal Y}$ at distance~$2$ from $x$.
By the definition of an e-trade, each of the $n+1$ neighbors of~$x$ is adjacent to at least one center~$y$ from~$C_{\mathcal Y}$. Since $x\notin C_{\mathcal Y}$,
any such $y$ is at distance~$2$ from~$x$ and therefore has exactly two common neighbors with $x$. Hence at least
\(
\left\lceil\frac{n+1}{2}\right\rceil=\frac n2+1
\)
vertices of~$C_{\mathcal Y}$ are at distance~$2$ from~$x$. Consequently,
\[
\AAA \gamma(x) =
\AAA \chi_{C_{\mathcal X}}(x) - \AAA \chi_{C_{\mathcal Y}}(x)
\le 1-\Bigl(\frac n2+1\Bigr)
=-\frac n2.
\]
This proves the first assertion of (*); the second follows
by symmetry.

Since $\gamma$ is a $\{0,\pm 1\}$-valued function, (*) implies
$\displaystyle \AAA \gamma(x)\cdot \gamma(x) \le -\frac{n}{2} \gamma(x)\cdot \gamma(x) $ for every vertex~$x$,
and hence
\begin{equation}\label{eq:rayleigh-upper}
\langle \gamma,\AAA \gamma\rangle
\le -\frac n2\langle \gamma,\gamma\rangle.
\end{equation}
On the other hand, the decomposition of $\gamma$ into the sum of its orthogonal projections $\gamma_i$
onto the eigenspaces of $\AAA $ (see Lemma~\ref{lem:A2eig}) gives
\begin{equation}\label{eq:rayleigh-lower}
\langle \gamma,\AAA \gamma\rangle
=
\sum_{i=0}^{n/2}\sum_{j=0}^{n/2} \langle \gamma_i,\AAA \gamma_j\rangle
=
\sum_{i=0}^{n/2}\sum_{j=0}^{n/2} \langle \gamma_i,\mu_j \gamma_j\rangle
=
\sum_{i=0}^{n/2}\mu_i\langle \gamma_i,\gamma_i\rangle
\ge
\min_{i}\mu_i\sum_{i=0}^{n/2}\langle \gamma_i,\gamma_i\rangle
=
-\frac n2\langle \gamma,\gamma\rangle,
\end{equation}
with equality if and only if $\gamma$ is an eigenfunction of $\AAA $ corresponding to its minimum eigenvalue $-n/2$. Since equality follows from~\eqref{eq:rayleigh-upper}, the proof is completed.
\end{proof}

\begin{lemma}\label{lem:Afm}
For every e-trade $({\mathcal X},{\mathcal Y})$ in $Q_{n+1}$, we have
\(
A\gamma=\mu.
\)
\end{lemma}

\begin{proof}
For a single e-capsule $K$ with centers $a,b$, we have
\begin{equation}\label{eq:1K1M}
A\chi_{C(K)}=\chi_{\Gamma(a)}+\chi_{\Gamma(b)}
            =\chi_K+\chi_{M(K)}.
\end{equation}
Indeed, every vertex of $K\setminus M(K)$ is adjacent to exactly one of the two
centers, while each midword is adjacent to both centers.

Using the definition of $\gamma$ and the linearity of $A$, we obtain
\[
A\gamma=\sum_{K\in {\mathcal X}} A \chi_{C(K)} - 
\sum_{K\in {\mathcal Y}} A \chi_{C(K)}
\stackrel{\eqref{eq:1K1M}}=
\Bigl(\sum_{K\in {\mathcal X}}\chi_K-\sum_{K\in {\mathcal Y}}\chi_K\Bigr)
+
\Bigl(\sum_{K\in {\mathcal X}}\chi_{M(K)}-\sum_{K\in {\mathcal Y}}\chi_{M(K)}\Bigr) = 0+\mu,
\]
where the last equality is straightforward from
the definition of an e-trade and the definition of~$\mu$.
\end{proof}

\begin{lemma}\label{lem:Amf}
For every e-trade $({\mathcal X},{\mathcal Y})$ in $Q_{n+1}$,
where $n$ is even, we have
\(
A\mu=\gamma.
\)
\end{lemma}

\begin{proof}
By Lemma~\ref{lem:Afm}, $A\mu=A^2\gamma$;
by~\eqref{eq:A2} we have
$A^2\gamma=(n+1)\gamma+2\AAA \gamma$;
 by Lemma~\ref{lem:A2f} we conclude
\( (n+1)\gamma+2\AAA \gamma
=(n+1)\gamma-n\gamma=\gamma.
\)
\end{proof}

\begin{corollary}\label{cor:pm1}
For every e-trade $({\mathcal X},{\mathcal Y})$ in $Q_{n+1}$,
where $n$ is even, $\gamma+\mu$ is an eigenfunction
of $Q_{n+1}$ with eigenvalue $1$.
\end{corollary}

\begin{proof}
Using Lemmas~\ref{lem:Afm} and~\ref{lem:Amf}, we obtain
$
A(\gamma+\mu)=A\gamma+A\mu=\mu+\gamma=\gamma+\mu.
$

It remains to note that $\gamma+\mu$ is nonzero, because $\gamma$ is nonzero and is supported on the even vertices, while $\mu$ is supported on the odd vertices.
\end{proof}

\begin{lemma}\label{lem:WDbound}
If $\beta$ is an eigenfunction 
of $Q_{N}$, where $N$ is odd, with eigenvalue~$-1$, then
\begin{equation}\label{eq:Nn}
\sum_{x}|\beta(x)|\ge 2^{\frac{N+1}{2}}\max_x |\beta(x)|. 
\end{equation}
\end{lemma}
\begin{proof}
Let $\beta$ be an eigenfunction 
of $Q_{N}$ with eigenvalue $-1$.
Write $N=2r+1$ and choose a vertex~$o$ where $|\beta|$ is maximal. By scaling the values of~$\beta$, we may assume without loss of generality that $\beta(o)=1$. 
For $i=-1,0,1,\ldots,N$, put
\[
L_i=\sum_{d(x,o)=i}\beta(x).
\]
Summing the equation $A\beta=-\beta$ over all vertices at distance~$i$ from~$o$, $i=0,1,\ldots,N-1$, gives
\begin{equation}\label{eq:weight-recurrence}
(i+1)L_{i+1}+(N-i+1)L_{i-1}=-L_i.
\end{equation}
A direct induction using recurrence \eqref{eq:weight-recurrence} and the initial values $L_{-1}=0$, $L_{0}=1$ yields (see also  \cite[Eqs.\,(4,5)]{EV:94})
\[
L_{2j+s}=(-1)^{j+s}\binom rj,
\qquad 0\le j\le r, \quad s\in\{0,1\}.
\]
Therefore
\(
\displaystyle
\sum_x|\beta(x)|
\ge \sum_{i=0}^{N}|L_i|
=2\sum_{j=0}^{r}\binom rj
=2^{r+1}
=2^{\frac{N+1}{2}}.
\)
\end{proof}

The following straightforward property of eigenfunctions is a special case of the standard reduction lemma for
Hamming-graph eigenspaces; see, e.g., \cite[Lemma~3]{ValVor2019}.

\begin{lemma}
\label{lem:n-1}
If $\alpha$ is an eigenfunction 
of $Q_{n+1}$ with eigenvalue~$a$, then
$\beta(y)=\alpha(y00)+\alpha(y01)+\alpha(y10)+\alpha(y11)$ is either identically zero or an eigenfunction
of $Q_{n-1}$ with eigenvalue~$a-2$.
\end{lemma}

\begin{proof}[Proof of the bound of Theorem~\ref{th:LB}] By Lemma~\ref{l:+-}, it is sufficient to prove the claim for an e-trade $({\mathcal X},{\mathcal Y})$.
Let $({\mathcal X},{\mathcal Y})$ be an e-trade.
Trivially, $|{\mathcal X}|=|{\mathcal Y}|$. Putting $t=|{\mathcal X}|=|{\mathcal Y}|$, we have to prove $t\ge 2^{n/2-1}$.

Set
\[
\alpha=\gamma+\mu.
\]
By Corollary~\ref{cor:pm1}, $\alpha$ is an eigenfunction with eigenvalue~$1$ of $Q_{n+1}$ that takes values in $\{0,\pm1\}$.

For an e-capsule $K\in {\mathcal X}\cup {\mathcal Y}$, define
\[
\|K\|_\alpha=|\{x\in C(K)\cup M(K):\alpha(x)\ne0\}|,
\]
and put
\[
R=\max_{K\in {\mathcal X}\cup {\mathcal Y}}\|K\|_\alpha.
\]
Since $\alpha\ne0$, we have $R>0$. Each nonzero value of $\alpha$ is counted in exactly one of the numbers~$\|K\|_\alpha$. Indeed, a center belonging to both $C_{\mathcal X}$ and $C_{\mathcal Y}$ gives value $\gamma=0$, whereas a center belonging to exactly one of these sets belongs to exactly one e-capsule in ${\mathcal X}\cup {\mathcal Y}$; the same argument applies to midwords. Therefore
\begin{equation}\label{eq:g-rho}
\sum_z|\alpha(z)|
=\sum_{K\in {\mathcal X}\cup {\mathcal Y}}\|K\|_\alpha
\le 2tR.
\end{equation}

Choose
$K_0\in {\mathcal X}\cup {\mathcal Y}$
with $\|K_0\|_\alpha=R$.
To simplify the notation, we assume without loss of generality that the centers of $K_0$ differ in the last two coordinates, i.e., $C({K_0})\cup M({K_0})=\{z00,z01,z10,z11\}$ for some $z\in\FF_2^{n-1}$.
For each $y\in\FF_2^{n-1}$, define
\begin{equation}
\label{eq:def_h}
\beta(y)=\alpha(y00)+\alpha(y01)+\alpha(y10)+\alpha(y11).
\end{equation}
\emph{We claim that $|\beta(z)|=R$.}
Indeed, if $K_0\in {\mathcal X}$, then
$\chi_{C_{\mathcal X}}+\chi_{M_{\mathcal X}}$
equals~$1$ on each of $z00$, $z01$, $z10$, $z11$, while $\chi_{C_{\mathcal Y}}+\chi_{M_{\mathcal Y}}$ takes values from $\{0,1\}$.
Since $\alpha=\chi_{C_{\mathcal X}}+\chi_{M_{\mathcal X}}-(\chi_{C_{\mathcal Y}}+\chi_{M_{\mathcal Y}})$, exactly $R$ of the four values are nonzero and all of them are $1$, so $\beta(z)=R$. Similarly, if $K_0\in {\mathcal Y}$, then $\beta(z)=-R$.

In particular, we have that 
\begin{equation}\label{eq:mxR}
    \max_y |\beta(y)| \ge R
\end{equation}
 and $\beta$ is not identically zero. 
By Lemma~\ref{lem:n-1}, $\beta$ is an eigenfunction of $Q_{n-1}$ with eigenvalue~$-1$, and by Lemma~\ref{lem:WDbound} inequality~\eqref{eq:Nn} holds, where $N=n-1$. Now, we have
$$
2tR 
\ \stackrel{\eqref{eq:g-rho}}{\ge}\ 
\sum_x |\alpha(x)| 
\ \stackrel{\eqref{eq:def_h}}{\ge}\ 
\sum_y |\beta(y)| 
\ \stackrel{\eqref{eq:Nn}}{\ge}\ 
2^{n/2} \max_y |\beta(y)|
\ \stackrel{\eqref{eq:mxR}}{\ge}\ 
2^{n/2} R.$$
Dividing the left and right parts by $2R$, we get the wanted $t \ge 2^{{n}/{2}-1} $.
\end{proof}

\section{The bound in Theorem~\ref{th:LB} is tight}
In this section, we will construct a capsule trade
attaining the bound in Theorem~\ref{th:LB},
i.e., prove the second claim in the theorem.
\begin{proof}[Proof of the tightness in Theorem~\ref{th:LB}]
We define $e=10...0\in \FF_2^{n/2}$ and
\begin{equation}\label{eq:exmpl}
\begin{array}{rcr}
 {\mathcal X} &=& \{\Gamma((y,y))\cup B((y+e,y)):\ y\in \FF_2^{n/2}, \text{ $y$ is even}\},
 \\
 {\mathcal Y} &=& \{\Gamma((y+e,y+e))\cup B((y+e,y)):\ y\in \FF_2^{n/2}, \text{ $y$ is even}\}.
\end{array}
\end{equation}

Straightforwardly, $|{\mathcal X}|=|{\mathcal Y}|=2^{n/2-1}$.
Assertions (i)--(iv) below show that $({\mathcal X},{\mathcal Y})$ is a capsule trade, by the definition.
\begin{enumerate}
    \item[(i)] \emph{${\mathcal X}$ (similarly, ${\mathcal Y}$) is a set of capsules}.
\end{enumerate}
    Indeed, since $(y,y)\in B((y+e,y))$, we have  $\Gamma((y,y))\cup B((y+e,y))=B((y,y))\cup B((y+e,y))$. The last set is a capsule by the definition.
\begin{enumerate}
    \item[(ii)] \emph{${\mathcal X}$ and ${\mathcal Y}$ are disjoint}. 
\end{enumerate}
Indeed, each capsule in ${\mathcal X}$ has a center of form $(y,y)$, where $y$ is even, which is not a center of any capsule in ${\mathcal Y}$. It remains to note that for $n>2$ a capsule uniquely determines its centers.
\begin{enumerate}
    \item[(iii)] \emph{the capsules in~${\mathcal X}$ (similarly, in~${\mathcal Y}$) are pairwise disjoint.}
\end{enumerate}
    Indeed, for different even $y$, $y'$ in $\FF_2^{n/2}$, the capsules $\Gamma((y,y))\cup B((y+e,y))$ and $\Gamma((y',y'))\cup B((y'+e,y'))$ are disjoint because the centers of the first capsule are at distance at least~$3$ from the centers of the second capsule (for example, $d((y,y),(y'+e,y'))=d(y,y'+e)+d(y,y')\ge 1+2$).
\begin{enumerate}
    \item[(iv)] 
    $\bigcup_{K\in {\mathcal X}} K = \bigcup_{K\in {\mathcal Y}} K$. 
\end{enumerate}
Indeed,
    since $\bigcup_{K\in {\mathcal X}} K = \bigcup_{y}\Gamma((y,y)) \cup \bigcup_{y}B((y+e,y))$ and $\bigcup_{K\in {\mathcal Y}} K = \bigcup_{y}\Gamma((y+e,y+e)) \cup \bigcup_{y}B((y+e,y))$, where the union is over all even $y\in\FF_2^{n/2}$,
    it is sufficient to show that
    \begin{equation}
    \label{eq:yyy'y'}
    \bigcup_{y}\Gamma((y,y))
    =
    \bigcup_{y'}\Gamma((y'+e,y'+e)).
    \end{equation}
    If $z \in \Gamma((y,y))$, then either $z=(y+e',y)$ or $z=(y,y+e')$ for some $e'\in\FF_2^{n/2}$ of weight~$1$. In both cases, $z\in \Gamma((y'+e,y'+e))$, where $y'=y+e'+e$, which is even. This shows the left-to-right inclusion in~\eqref{eq:yyy'y'}. The right-to-left inclusion is similar.
\medskip

(i)--(iv) show that $({\mathcal X},{\mathcal Y})$ is a trade by the definition. By construction, $|{\mathcal X}|=|{\mathcal Y}|=2^{n/2-1}$, i.e., $({\mathcal X},{\mathcal Y})$ attains the bound.
\end{proof}
The example in the proof also replies
to the following natural question:
does the function
$\alpha = \chi_{C_{\mathcal X}}+\chi_{M_{\mathcal X}}-\chi_{C_{\mathcal Y}}-\chi_{M_{\mathcal Y}}$,
which plays a crucial role in the proof of Theorem~\ref{th:LB}, uniquely determines
the e-trade $(\mathcal X,\mathcal Y)$?
The capsule trade $(\mathcal X,\mathcal Y)$
defined by~\eqref{eq:exmpl} and the trade $(\mathcal X',\mathcal Y')$ defined by
\begin{equation*}
\begin{array}{rcr}
 {\mathcal X}' &=& \{\Gamma((y,y))\cup B((y,y+e)):\ y\in \FF_2^{n/2}, \text{ $y$ is even}\},
 \\
 {\mathcal Y}'& = &\{\Gamma((y+e,y+e))\cup B((y,y+e)):\ y\in \FF_2^{n/2}, \text{ $y$ is even}\}
\end{array}
\end{equation*}
correspond, after extension, to the same eigenfunction~$\alpha$ with support
$\{(y,y,s):\ y\in \FF_2^{n/2},\ s\in \FF_2\}
$,
while the set of common centers of ${\mathcal X}$ and ${\mathcal Y}$ is different from the set of common centers of ${\mathcal X}'$ and ${\mathcal Y}'$.
\begin{corollary}\label{cor:det}
For each even $n\ge 4$, there are different
e-capsule trades $(\mathcal X,\mathcal Y)$
corresponding to the same eigenfunction
$\alpha = \chi_{C_{\mathcal X}}+\chi_{M_{\mathcal X}}-\chi_{C_{\mathcal Y}}-\chi_{M_{\mathcal Y}}$.
\end{corollary}

\section{Connection with diamond-trades}
\label{s:diamond}

\begin{definition}[$\Diamond$-ball, $\Diamond$-code, $\Diamond$-trade]
A \emph{diamond} is the set of $4$ vertices of $Q_{n+1}$ inducing a cycle.
A \emph{$\Diamond$-ball} is the union of the neighborhoods of the $4$ vertices of a diamond.
A \emph{$\Diamond$-code} is the union of diamonds such that the corresponding $\Diamond$-balls partition $Q_{n+1}$.
A \emph{$\Diamond$-trade} is a pair $({\mathcal X},{\mathcal Y})$ of nonempty disjoint collections of
$\Diamond$-balls such that
\begin{enumerate}
    \item the $\Diamond$-balls in ${\mathcal X}$ are pairwise disjoint;
     the $\Diamond$-balls in ${\mathcal Y}$ are pairwise disjoint;
    \item the unions of the $\Diamond$-balls in the two collections coincide:
    \( \displaystyle
    \sum_{D\in {\mathcal X}}\chi_D=\sum_{D\in {\mathcal Y}}\chi_D.
    \)
\end{enumerate}
\end{definition}

\begin{proposition}[see \cite{BorEtzRoth2025},\cite{EtzKroShiSon2026}]

The following objects are in one-to-one correspondence:
\begin{itemize}
 \item[\rm(i)] $1$-covering codes in $Q_n$ that attain bound~\eqref{eq:Clb};
 \item[\rm(ii)] partitions of $\FF_2^{n}$ into capsules;
 \item[\rm(iii)] partitions of the set of odd words of $\FF_2^{n+1}$ into e-capsules;
 \item[\rm(iv)] partitions of $\FF_2^{n+1}$ into $\Diamond$-balls.
\end{itemize}
\end{proposition}
\begin{remark}
The $\Diamond$-codes are a special case of completely regular codes, namely, the completely regular codes
with quotient matrix $\Diamond = \begin{pmatrix}
                                  2 & n-1 \\ 1 & n
                                 \end{pmatrix}$,
which means that every codeword has exactly $2$ codeword neighbors and every non-codeword has exactly $1$ codeword neighbor. Completely regular codes in general have many strong
structural and algebraic properties (see, e.g., \cite{KP:Ch1}), including spectral restrictions; some of them were used in~\cite{EtzKroShiSon2026} to derive properties of the corresponding $1$-covering codes. Some of these properties carry over to trades. For example, capsule trades need not be antipodal, but for even $n$ they still give rise to eigenfunctions of the hypercube (Corollary~\ref{cor:pm1}).
\end{remark}
The partitions in (ii), (iii), and~(iv) give rise to capsule trades, e-capsule trades, and $\Diamond$-trades, respectively. We have already established the equivalence of the first two notions. For even $n$, Theorem~\ref{th:c-d} characterizes all e-capsule trades in terms of $\Diamond$-balls. Theorem~\ref{th:c-d2} shows that e-capsule trades with no common centers correspond precisely to $\Diamond$-trades in which no two diamonds from opposite parts share a vertex. As the computational results in Section~\ref{s:classification} show, for even $n\ge 8$ there are more e-capsule trades than $\Diamond$-trades in $Q_{n+1}$.

For an e-capsule $K$, by $\overline K$ we denote the corresponding $\Diamond$-ball, i.e., the union of the neighborhoods of two centers and two midwords of~$K$. For a set ${\mathcal Z}$ of e-capsules, $\overline{\mathcal Z}$ denotes the set of the corresponding $\Diamond$-balls: $\overline{\mathcal Z}= \{ \overline K:\ K\in {\mathcal Z} \}$.
\begin{theorem}\label{th:c-d}
For even $n$, the pair $({\mathcal X},{\mathcal Y})$ of disjoint collections of e-capsules in $Q_{n+1}$
is an e-trade if and only if the pair $(\overline {\mathcal X},\overline {\mathcal Y})$ of collections of $\Diamond$-balls satisfies
\begin{itemize}
 \item[\rm(i)] two different $\Diamond$-balls in $\overline {\mathcal X}$ or in $\overline {\mathcal Y}$ have no common odd vertex;
 \item[\rm(ii)]
 $\displaystyle \sum_{\overline K \in \overline {\mathcal X}}\chi_{\overline K} = \sum_{\overline K \in \overline {\mathcal Y}}\chi_{\overline K}$.
\end{itemize}
\end{theorem}
\begin{proof}
 The ``if'' statement is trivial:
 since an e-capsule $K$ is the set of odd vertices
 of the corresponding $\Diamond$-ball $\overline K$,  (i) and (ii) automatically imply conditions 1 and 2 of the definition of an~e-trade (Definition~\ref{d:e-c-t}).

 To show the ``only if'', consider an e-trade
 $({\mathcal X},{\mathcal Y})$ and the corresponding pair $(\overline {\mathcal X},\overline {\mathcal Y})$ of collections of $\Diamond$-balls. Condition (i) and the restriction of (ii) to the set of odd vertices are straightforward
 from the definition of an~e-trade. It remains to show that
 \begin{itemize}
 \item[\rm(ii')] For every even vertex $z$ of $Q_{n+1}$, $|\{\overline K\in \overline {\mathcal X}:\ z\in \overline K\}|=|\{\overline K\in \overline {\mathcal Y}:\ z\in \overline K\}|$.
\end{itemize}
This follows from Corollary~\ref{cor:pm1}. Indeed, for an even vertex~$z$ and an e-capsule~$K$,
\[
 \chi_{\overline K}(z)=A\chi_{M(K)}(z)-\chi_{C(K)}(z).
\]
Indeed, the right-hand side is $1$ when $z\in\overline K$ and $0$ otherwise: if $z$ is a center of~$K$, then it is adjacent to both midwords, while every other even vertex of~$\overline K$ is adjacent to exactly one midword. Therefore,
\[
\begin{split}
&|\{\overline K\in\overline {\mathcal X}:z\in\overline K\}|
-|\{\overline K\in\overline {\mathcal Y}:z\in\overline K\}|\\
&\qquad=A\mu(z)-\gamma(z).
\end{split}
\]
By Corollary~\ref{cor:pm1}, $\alpha=\gamma+\mu$ satisfies $A\alpha=\alpha$. Since $z$ is even, $A\gamma(z)=0$ and $\mu(z)=0$, so $A\mu(z)=\gamma(z)$. Hence the last displayed difference is zero, proving~(ii').
\end{proof}
\begin{theorem}\label{th:c-d2}
For even $n$, the pair $({\mathcal X},{\mathcal Y})$ of collections of e-capsules in $Q_{n+1}$
is an e-trade with disjoint sets $C_{\mathcal X}$, $C_{\mathcal Y}$ of centers if and only if the pair $(\overline {\mathcal X},\overline {\mathcal Y})$
is a $\Diamond$-trade and the underlying diamond of each $D\in \overline {\mathcal X}$ is disjoint from the underlying diamond of each $D'\in \overline {\mathcal Y}$.
\end{theorem}
\begin{proof}
 Again, the ``if'' part of the statement is trivial.

 For the ``only if'' part, taking into account Theorem~\ref{th:c-d}, it is sufficient to show that
 \begin{itemize}
  \item[(*)] \emph{$M_{\mathcal X}$ and $M_{{\mathcal Y}}$ are disjoint\\
  and that}
  \item[(**)] \emph{two $\Diamond$-balls from $\overline {\mathcal X}$ (respectively, $\overline {\mathcal Y}$) do not intersect in even vertices.}
 \end{itemize}
 We first show that
 \begin{itemize}
  \item[(***)]
  \emph{the set of centers $C_{\mathcal X} \cup C_{\mathcal Y}$ is antipodal to the set of midwords $M_{\mathcal X} \cup M_{\mathcal Y}$, i.e., $x \in C_{\mathcal X} \cup C_{\mathcal Y}$ if and only if $x + 11...1 \in M_{\mathcal X} \cup M_{\mathcal Y}$.}
 \end{itemize}
 Indeed, the function
 $\alpha = \gamma+\mu$, where $\gamma=\chi_{C_{\mathcal X}} - \chi_{C_{\mathcal Y}}$ and $\mu=\chi_{M_{\mathcal X}} - \chi_{M_{\mathcal Y}}$,
 is an eigenfunction of~$Q_{n+1}$ with eigenvalue~$1$. Using the standard character basis of the eigenspaces of the hypercube (see, e.g., \cite{ValVor2019}), every eigenfunction of~$Q_{n+1}$ with eigenvalue~$1$ is antipodal or minus-antipodal (depending on the eigenvalue and~$n$, see Remark~\ref{r:pm} below),
 i.e.,
 \begin{equation}\label{eq:anti}
 g(x)=\pm g(x+11...1).
 \end{equation}
 Since $C_{\mathcal X}$ and $C_{\mathcal Y}$ are disjoint, their union is the set of even nonzeros of~$\alpha$. By~\eqref{eq:anti}, the odd nonzeros are antipodal to the even nonzeros, and their number is also $2|{\mathcal X}|+2|{\mathcal Y}|$. The odd nonzeros are precisely the support of~$\mu$. Since
 \[
 |M_{\mathcal X}|+|M_{\mathcal Y}|=2|{\mathcal X}|+2|{\mathcal Y}|,
 \]
 the equality $|\operatorname{supp}(\mu)|=|M_{\mathcal X}|+|M_{\mathcal Y}|$ implies $M_{\mathcal X}\cap M_{\mathcal Y}=\emptyset$. Thus the odd nonzeros are exactly $M_{\mathcal X}\cup M_{\mathcal Y}$, proving~(***) and~(*).

 It remains to prove~(**). By~\eqref{eq:anti} and~(***), the antipodal map sends $C_{\mathcal X}$ to $M_{\mathcal X}$ and $C_{\mathcal Y}$ to $M_{\mathcal Y}$ when $n\equiv0\pmod4$, and sends $C_{\mathcal X}$ to $M_{\mathcal Y}$ and $C_{\mathcal Y}$ to $M_{\mathcal X}$ when $n\equiv2\pmod4$. Hence it maps the underlying diamonds corresponding to one component of the trade to underlying diamonds corresponding to one component (the same or the other one, respectively). Therefore, an intersection in an even vertex of two $\Diamond$-balls from the same component would, after applying the antipodal map, give an intersection in an odd vertex of two $\Diamond$-balls from the same component. The latter is impossible because the corresponding e-capsules are pairwise disjoint.
\end{proof}
\begin{remark}\label{r:pm}
An eigenvalue-$1$ eigenfunction of $Q_{n+1}$ is antipodal if $n+1\equiv 1\bmod 4$ and minus-antipodal if $n+1\equiv 3\bmod 4$. Under the hypothesis of Theorem~\ref{th:c-d2}, the antipode
of $C_{\mathcal X}$ is $M_{\mathcal X}$ in the former case and $M_{\mathcal Y}$ in the latter.
The latter case means that for $n\equiv 2\bmod 4$, $\overline{\mathcal X}$ is equivalent to $\overline{\mathcal Y}$ and, in particular, ${\mathcal X}$ uniquely determines ${\mathcal Y}$.
For $n\equiv 0\bmod 4$, this is not the case in general.
\end{remark}

\section{Classification of e-capsule trades for small lengths}\label{s:classification}
In this section, we present the classification of e-capsule trades in $Q_n$ for $n=7,8,9$. We first state the results and then describe the computational approach in a separate subsection.
\begin{proposition}[computational results, $n=9$]
Up to equivalence, there are $2389$ minimal e-capsule trades $({\mathcal X},{\mathcal Y})$ in $Q_{9}$.
All $2365$ antipodal trades can be obtained from a pair of extended NP1CCs: for every such trade there are two complete e-capsule partitions ${\mathcal P}$ and ${\mathcal P}'$ corresponding to extended NP1CCs such that
\[
{\mathcal X}={\mathcal P}\setminus {\mathcal P}',\qquad {\mathcal Y}={\mathcal P}'\setminus {\mathcal P}.
\]
None of the $24$ nonantipodal trades can be obtained in this way.
Among them, $2042$ have common centers, i.e., $C_{\mathcal X}\cap C_{\mathcal Y}\ne\emptyset$, and $347$ do not.
The distribution according to the order of the automorphism group and the volume is shown in Table~\ref{tab:9}.
\begin{table}[ht]
$$
\begin{array}{|c|ccccc|}\hline
& \multicolumn{5}{|c|}{\text{volume}}
 \\ \hline
|\mathrm{Aut}| & 8 & 10 & 12 & 14 & 16 \\ \hline
1536\cdot 2 & 1 & 0 &  0 &  0 &  0 \\
384\cdot 2 & 1 & 0 &  0 &  0 &  0 \\
256\cdot 2 & 0 & 0 &  0 &  0 &  1 \\
192\cdot 2 & 0 & 0 &  1 &  0 &  1 \\
168\cdot 2 & 0 & 0 &  0 &  1 &  0 \\
128\cdot 2 & 1 & 0 &  0 &  0 &  7 \\
96\cdot 2 & 0 & 0 &  1 &  0 &  1 \\
96\cdot 1 & 0 & 0 &  1 &  0 &  0 \\
84\cdot 2 & 0 & 0 &  0 &  1 &  0 \\
64\cdot 2 & 2\,(1) & 0 &  0 &  0 &  9 \\
64\cdot 1 & 0 & 0 &  0 &  0 &  3 \\
48\cdot 2 & 0 & 0 &  3 &  0 &  5 \\
48\cdot 1 & 0 & 0 &  1 &  0 &  1 \\
42\cdot 2 & 0 & 0 &  0 &  1 &  0 \\
42\cdot 1 & 0 & 0 &  0 &  1 &  0 \\
32\cdot 2 & 2\,(2) & 0 &  4 &  0 &  33 \\
32\cdot 1 & 0 & 0 &  1 &  0 &  15 \\
24\cdot 2 & 2\,(1) & 0 &  3 &  0 &  4     \\ \hline
\end{array}\quad
\begin{array}{|c|ccccc|}\hline
& \multicolumn{5}{|c|}{\text{volume}}
 \\ \hline
|\mathrm{Aut}| & 8 & 10 & 12 & 14 & 16 \\ \hline
24\cdot 1 & 0 & 0 &  1 &  0 &  3 \\
16\cdot 2 & 1\,(1) & 0 &  6\,(1) &  0 &  33 \\
16\cdot 1 & 0 & 0 &  4 &  0 &  39 \\
12\cdot 2 & 0 & 4\,(2) &  2 &  4 &  14 \\
12\cdot 1 & 0 & 0 &  1 &  2 &  13 \\
8\cdot 2 & 1\,(1) & 0 &  5\,(4) &  0 &  41 \\
8\cdot 1 & 0 & 0 &  5\,(3) &  0 &  88 \\
6\cdot 2 & 4\,(4) & 0 &  0 &  7 &  11 \\
6\cdot 1 & 0 & 0 &  0 &  15 &  24 \\
4\cdot 2 & 2\,(2) & 0 &  3 &  12 &  73 \\
4\cdot 1 & 0 & 0 &  4\,(1) &  5 &  157 \\
3\cdot 2 & 0 & 1\,(1) &  0 &  3 &  8 \\
3\cdot 1 & 0 & 0 &  0 &  5 &  20 \\
2\cdot 2 & 0 & 0 &  0 &  15 &  110 \\
2\cdot 1 & 0 & 0 &  0 &  23 &  353 \\
1\cdot 2 & 0 & 0 &  0 &  6 &  138 \\
1\cdot 1 & 0 & 0 &  0 &  7 &  1008 \\  \hline
\end{array}
$$
    \caption{The number of nonequivalent minimal e-capsule trades $({\mathcal X},{\mathcal Y})$, arranged by their volume $|{\mathcal X}|$ and the order of their automorphism group ($\cdot 2$ means that there is an automorphism that swaps ${\mathcal X}$ and~${\mathcal Y}$). When nonzero, the number of nonantipodal trades is shown in parentheses. }
    \label{tab:9}
\end{table}

The total number of minimal e-trades in $Q_{9}$ is $2\cdot 260173114560$ when the ordered pairs $({\mathcal X},{\mathcal Y})$ and $({\mathcal Y},{\mathcal X})$ are counted as different.

Among the $2389$ nonequivalent trades, only $24$ are nonantipodal, with volumes $8$, $10$, or $12$. All of them have common centers; the number of common centers can be $4$, $8$, $10$, or $12$. The most symmetric nonantipodal trade
$[(000000000,$\!\ $000000011),$\!\ $(000011101,$\!\ $000011110),$\!\ $(001100101,$\!\ $001110100),$\!\ $(110000101,$\!\ $110001100),$\!\ $(001101010,$\!\ $001111011),$\!\ $(110010010,$\!\ $110011011),$\!\ $(111100011,$\!\ $111100110),$\!\ $(111111000,$\!\ $111111101)],$\!\ $[(000000000,$\!\ $000000101),$\!\ $(000011011,$\!\ $000011110),$\!\ $(001100011,$\!\ $001101010),$\!\ $(110000011,$\!\ $110010010),$\!\ $(111100101,$\!\ $111100110),$\!\ $(001110100,$\!\ $001111101),$\!\ $(111111000,$\!\ $111111011),$\!\ $(110001100,$\!\ $110011101)]$ has $64\cdot 2$ automorphisms.
\end{proposition}

\begin{proposition}[computational results, $n=7$]
In $Q_{7}$, there are exactly $4$ nonequivalent minimal e-capsule trades,
with automorphism group orders $128\cdot 2$, $32\cdot 2$, $16\cdot 2$, and $8\cdot 2$,
respectively. All have volume~$4$ and are antipodal:
$$
\begin{array}{r@{\ }c@{\ }c@{\ }l} \
(\{(0000101,0000110),&(0011000,0011011),&(1100000,1100011),&(1111101,1111110)\},\\
\{(0000000,0000011),&(0011101,0011110),&(1100101,1100110),&(1111000,1111011)\}),\\[0.3ex]
(\{(0000000,0000101),&(0011011,0011110),&(1100011,1100110),&(1111000,1111101)\},\\
\{(0000000,0000011),&(0011101,0011110),&(1100101,1100110),&(1111000,1111011)\}),\\[0.3ex]
(\{(0000101,0001100),&(0010010,0011011),&(1100000,1100011),&(1111101,1111110)\},\\
\{(0000000,0000011),&(0011101,0011110),&(1100101,1101100),&(1110010,1111011)\}),\\[0.3ex]
(\{(0000000,0000101),&(0011011,0011110),&(1100011,1101010),&(1110100,1111101)\},\\
\{(0000000,0000011),&(0011101,0011110),&(1100101,1110100),&(1101010,1111011)\}).
\end{array}
$$
\end{proposition}

E-capsule trades in $Q_{n}$ for even $n$ are less relevant to our main motivation because
they are not related to the lower bound on the size of covering codes considered above. However, our
program does not distinguish the parity of~$n$, so we obtain the following classification as well.

\begin{proposition}[computational results, $n=8$]
In $Q_{8}$, there are exactly $5$ nonequivalent minimal e-capsule trades,
with automorphism group orders $256\cdot 2$, $192\cdot 2$, $24\cdot 2$, $16\cdot 2$, and $8\cdot 2$,
and volumes $8$, $6$, $6$, $6$, and $6$, respectively:
\begingroup\small
\[
\begin{array}{r@{\ }c@{\ }c@{\ }l} \
(\{(00000000,00000011),&(01001101,10001101),  &  (00110101,00111001),&(11010001,11100001),\\
  (11000110,11001010),&(01110010,10110010),  &  (00011110,00101110),&(11111100,11111111)\},\\
\{(00000101,00001001),&(00010010,00100010),  &  (11000000,11000011),&(01001110,10001110),\\
  (00111100,00111111),&(11110110,11111010),  &  (01110001,10110001),&(11011101,11101101)\}),\\
(\{(00000000,00000011),&(00011101,00101101),  &  (11000101,11001001),&(11010010,11100010),\\
  (00110110,00111010),&(11111100,11111111)\},&\{(00000101,00001001),&(00010010,00100010),\\
  (11000000,11000011),&(11011101,11101101),  &  (00111100,00111111),&(11110110,11111010)\}),\\
(\{(00000101,00001100),&(00010010,00110000),  &  (11000000,11000011),&(00101011,00111111),\\
  (11011110,11111010),&(11101101,11110101)\},&\{(00000000,00000011),&(00101101,00110101),\\
  (11000101,11001100),&(00011110,00111010),  &  (11010010,11110000),&(11101011,11111111)\}),\\
(\{(00000000,00000011),&(00011101,00011110),  &  (01100101,11000101),&(01111011,11011011),\\
  (10100110,11100010),&(10111000,11111100)\},&\{(00000000,00000101),&(00011011,00011110),\\
  (01100011,11000011),&(10100110,11100100),  &  (01111101,11011101),&(10111000,11111010)\}),\\
(\{(00000000,00000011),&(00011101,00011110),  &  (01100101,11000101),&(01111011,11011011),\\
  (10101010,11100010),&(10110100,11111100)\},&\{(00000000,00000101),&(00011011,00011110),\\
  (01100011,11000011),&(10101010,11111010),  &  (01111101,11011101),&(10110100,11100100)\}),
\end{array}
\]
\endgroup
\end{proposition}
\subsection{Computational approach}

For a pair $c=\{a,b\}$ of even vertices at distance~$2$, write $\Gamma(c)=\Gamma(a)\cup\Gamma(b)$ for the corresponding e-capsule.
By vertex and coordinate transitivity, every e-capsule in $Q_9$ is equivalent to $\Gamma(\{000000000,000000011\})$. We therefore start with the pair of collections
\[
{\mathcal E}_0^0=\{\Gamma(\{000000000,000000011\})\},\qquad {\mathcal E}_1^0=\emptyset,
\]
and apply the following recursive procedure, starting with $i=0$.
\begin{enumerate}
  \item[(i)] Set
  \[
  \Delta:=\bigcup_{K\in {\mathcal E}_0^i}\!\!K
  \ \setminus
  \bigcup_{K\in {\mathcal E}_1^i}\!\!K.
  \]
  \item[(ii)] If $\Delta=\emptyset$, report $({\mathcal E}_0^i,{\mathcal E}_1^i)$ as a trade and stop this branch.
  \item[(iii)] Otherwise, find every collection ${\mathcal D}$ of pairwise disjoint e-capsules such that
  \begin{itemize}
                                                                                              \item $\displaystyle K\cap\Delta\ne\emptyset\quad\text{for all } K\in {\mathcal D}$,
                                                                                               \item $\displaystyle K\cap K' =\emptyset\quad \text{for all } K\in {\mathcal D}, \  K'\in {\mathcal E}_1^i$,
                                                                                               \item  $\displaystyle  \Delta\subseteq\bigcup_{K\in {\mathcal D}}K$.
                                                                                             \end{itemize}
  Thus, ${\mathcal E}_1^i\cup {\mathcal D}$ is a minimal feasible completion of ${\mathcal E}_1^i$ that covers~$\Delta$.
  \item[(iv)] For each such ${\mathcal D}$, set
  \[
  {\mathcal E}_0^{i+1}:={\mathcal E}_1^i\cup {\mathcal D},\qquad {\mathcal E}_1^{i+1}:={\mathcal E}_0^i,
  \]
  and repeat the procedure from step~(i) with $i:=i+1$.
\end{enumerate}
At the first round ($i=0$), equivalence rejection is applied: we found $1195381215$ continuations ${\mathcal D}$ of $({\mathcal E}_0^0,{\mathcal E}_1^0)$, forming $62745$ equivalence classes, and only one representative of each class is processed further. Most of the resulting partial solutions have no nontrivial automorphisms. For this reason, equivalence rejection is not performed at the subsequent intermediate rounds: its computational cost is not compensated by a sufficient reduction in the number of partial solutions. Finally, all trades obtained at step~(ii) are checked for equivalence, and one representative of each class is retained.

The collections ${\mathcal D}$ were generated using a modification of the \texttt{libexact} package of Kaski and Pottonen~\cite{KasPot08}. The package implements Knuth's Algorithm~X using dancing links to find exact covers (more generally, exact covers of multisets). Our modification additionally checks that the selected e-capsules are pairwise disjoint outside~$\Delta$ as well. Equivalence testing and automorphism-group computations were performed using \texttt{nauty/Traces} of McKay and Piperno~\cite{nauty2014}.

We used two further improvements. First, although the $1195381215$ continuations at the first round can be generated in several hours, testing all of them directly for equivalence would require substantially more resources. To reduce this cost, we perform equivalence testing only for continuations containing one of the e-capsules $\Gamma(\bar c_i)$, where
\[
\begin{array}{lll}
\bar c_0=(000000000,000000101), &
\bar c_1=(000000000,000001100), &
\bar c_2=(000000101,000000110),\\
\bar c_3=(000000101,000001001), &
\bar c_4=(000000101,000001100), &
\bar c_5=(000000101,000011101).
\end{array}
\]
These six cases represent all nonequivalent ways to cover the vertex $000000001$. Under these restrictions we obtained representatives of all $62745$ equivalence classes of $({\mathcal E}_0^1,{\mathcal E}_1^1)$. The orbit sizes, computed from the automorphism-group orders, sum to $1195381215$, the total number of first-round continuations; this independently verifies the completeness of the equivalence rejection at this round.

The second improvement uses the observation that the continuations containing $\Gamma(\bar c_0)$ or $\Gamma(\bar c_1)$ yield all equivalence classes of minimal e-trades having at least one common center. Consequently, when processing the remaining cases $\Gamma(\bar c_i)$, $i=2,3,4,5$, we may forbid common centers at every subsequent round, substantially reducing the search.

Most of the computation time (less than one CPU core-month) was spent in the second and third rounds ($i=1$ and $i=2$). All $62745$ nonequivalent pairs $({\mathcal E}_0^1,{\mathcal E}_1^1)$ can be continued to $({\mathcal E}_0^2,{\mathcal E}_1^2)$ at round $i=1$, whereas only $53$ can be continued to $({\mathcal E}_0^3,{\mathcal E}_1^3)$ at round $i=2$ (with the second improvement above taken into account, which may affect this number).

\subsection{Nonminimal trades and unextended trades}

Among the dimensions considered, nonminimal e-trades exist
only in $Q_9$ and are necessarily unions of two e-trades
of volume~$8$. To complete an e-trade of volume~$8$ to a
nonminimal one, we have to partition the set of uncovered
odd vertices into e-capsules in two different ways.
Of the $17$ nonequivalent e-trades of volume~$8$, the $12$
nonantipodal ones admit no such partition. For the remaining
five, the numbers of such partitions are $2$, $4$, $4$,
$6$, and~$6$. Different choices of an ordered pair of these
partitions may result in nonequivalent trades. Altogether,
there are $19$ nonequivalent nonminimal e-trades in $Q_9$.
(More generally, the possibility of partitioning the same
set into capsules in more than two ways is related to the
concept of a \emph{$k$-way trade}.)

Projecting an e-trade in $Q_{n+1}$ along different coordinates may result in nonequivalent capsule trades in $Q_n$. The number of equivalence classes obtained from a given e-trade equals the number of orbits of its automorphism group on the coordinates. In this way, we obtain the following numbers of nonequivalent capsule trades:
\begin{itemize}
\item in $Q_6$, $13$ trades of volume~$4$;
\item in $Q_7$, $11$ and $1$ trades of volumes
      $6$ and $8$, respectively;
\item in $Q_8$, $55$, $20$, $210$, $637$, and $16474$
      minimal trades of volumes $8$, $10$, $12$, $14$,
      and $16$, respectively, and $58$ nonminimal
      trades of volume~$16$.
\end{itemize}

\section{Conclusion}

The trades we considered are naturally related to a class of optimal $1$-covering codes.
In particular, the condition $n\equiv 0\bmod 2$ and the disjointness condition (p.1 in Definitions~\ref{d:c-t} and~\ref{d:e-c-t}) naturally arise from the applicability condition for bound~\eqref{eq:Clb} and the equivalence of codes attaining it to partitions into capsules. Removing any of these conditions makes the question less motivated but still intriguing. Moreover, such a removal invalidates one of the key arguments in the proof of Lemma~\ref{lem:A2f}, where it is essentially used that $\lceil \frac{n+1}2 \rceil = \frac n2+1$. What is the minimum volume of a capsule trade for odd \(n\)? How does the minimum volume change if we allow capsules within each part of a trade to overlap, retaining the equality of the sums of their characteristic functions?

\section*{Acknowledgments}

The work of Minjia Shi was supported
by the National Natural Science Foundation of China (Nos. 12471490 and 12401683). The work of Denis Krotov
was supported within the framework of the state contract of the Sobolev Institute of Mathematics, project
FWNF-2026-0011. The work of Wenhao Song is part of his M.Sc. theses in the Technion under the supervision of Professor Tuvi Etzion. 
The roles of the authors in developing theoretical proofs, making computations, and preparing the manuscript are equal.
\section*{Data availability statement}
The data supporting the computational classification of e-capsule trades presented in Section~\ref{s:classification} are openly available in Zenodo at
\url{https://doi.org/10.5281/zenodo.22968230} (the DOI link does not work before finalizing; a working temporary link is \url{https://tinyurl.com/mtxhpvrh}).

\end{document}